\documentclass[11pt]{amsart}
\usepackage{graphicx}
\usepackage{latexsym}
\usepackage{amsfonts,amsmath,amssymb}
\usepackage{url}
\usepackage{tikz}
\usepackage{float}
\newtheorem{theorem}{Theorem}[section]								
\newtheorem{lemma}[theorem]{Lemma}

\usepackage{color}

\def\part{\partial}

\def\b1{\bold 1}

\newcommand{\beq}{\begin{equation}}
\newcommand{\eeq}{\end{equation}}

\newtheorem{question}[theorem]{Question}

\theoremstyle{remark}

\numberwithin{equation}{section}
\date{\today}

\begin{document}

\title[The generating function for $Av_n(4123,4231)$ is not D-finite]{The generating function for $Av_n(4123,4231)$ is not D-finite}
\author {Michael Waite}
\address{Department of Mathematics, University of Florida, Gainesville, FL 32601}
\email{michael.waite@ufl.edu}

\begin{abstract} 
    We prove that the generating function for the numbers $|Av_n(4123,4231)|$ of permutations avoiding the patterns $4123$ and $4231$ is not D-finite.
\end{abstract}

\maketitle

\section{Introduction}

Let $Av_n(S)$ be the set of permutations of length $n$ avoiding the patterns in set $S$. For sets $S$ which consist of two patterns of length $4$, there are $56$ cases up to symmetry. Of these, there are $53$ whose generating functions are known, the final of which were determined in 2018 by Miner and Pantone \cite{MinerPantone}, and polynomial-time counting algorithms were found for the remaining $3$ by Albert et al. \cite{Albert} also in $2018$, and further conjectured to have generating functions which are not differentiably algebraic.

One of these remaining $3$ classes is $Av_n(4123,4312)$. In fact, the refinement $Av_n(4123,4231,4312)$ was recently unknown and conjectured to have a generating function that is not differentiably algebraic \cite{Albert}, until an exact solution was found in 2024 by Bousquet-Mélou, Bouvel and, Pantone \cite{BBP}. Most relevant to this work, recently Zinn-Justin \cite{Zinn-Justin} has jointly considered the cases $Av_n(4123,4312)$ and $Av_n(4123,4231,4312)$ and shown that the generating functions for these classes are not D-finite. To do this, he obtains functional equations for multivariate generating functions of these classes by inserting a new maximum and keeping track of certain statistics, then uses some clever techniques to eliminate all of the auxiliary variables and obtain an expression for the ordinary generating functions. With these expressions, he then constructs infinite families of singularities to show non-D-finiteness.

Another one of these remaining $3$ classes is $Av_n(4123,4231)$. Notably, the class $Av_n(4123,4231,4312)$ is also a refinement of this class. Inspired by the method of Zinn-Justin, this seemed to be the obvious next choice to try. Zinn-Justin's method is essentially to take a 3-variate generating function, use the kernel method to remove one variable, and then if the remaining functional equation is in a nice enough form, solve it as a q-difference equation to remove another variable, so that there is only one variable remaining. For the class $Av_n(4123,4231)$, the natural multivariate generating function is 4-variate, but it turns out that the functional equation is so nice that we can eliminate two variables by successive applications of the kernel method, and then still solve the remaining functional equation as a q-difference equation to remove a third variable.

This paper will be structured as follows. In Section $2$, we will define the 4-variate generating function for $Av_n(4123,4231)$, and construct its functional equation via maximum insertion. In Section $3$, we will simplify this functional equation by applying the kernel method twice, to obtain a functional equation on bivariate generating functions. In Section $4$, we will solve this functional equation to give an expression for the desired univariate functional equation. In section $5$, we will use this expression to find singularities, and ultimately prove that the generating function is not D-finite.

\section{The Generating Function}
Let $p\in Av_n(4123,4231)$. We will construct another permutation in $Av_n(4123,4231)$ by inserting the entry $n+1$ into $p$. Since we cannot place $n+1$ before a $123$ or $231$ pattern in $p$, we can look at the largest suffix of $p$ that is in $Av_n(123,231)$ and restrict to just looking at what happens when we insert in each position in this suffix. Call this largest suffix $\sigma(p)$.

Now, notice that every permutation in $Av_n(123,231)$ looks like $\delta_a \ominus (\delta_b \oplus \delta_c)$ where $\delta_m$ is a decreasing sequence of length $m$. For $\sigma(p) \in Av_n(123,231)$, let $A,B,C$ be the blocks of entries that form the decreasing sequences. To make this decomposition unique, we let an entry lie in $A$ if it is above and to the left an entry in $B$ and an entry in $C$, let an entry lie in $B$ if it is below and to the left of an entry in $C$, and otherwise let the entry lie in $C$, and we do not allow $C$ to be empty.
\\
\begin{center}
    \includegraphics[width=.5\textwidth]{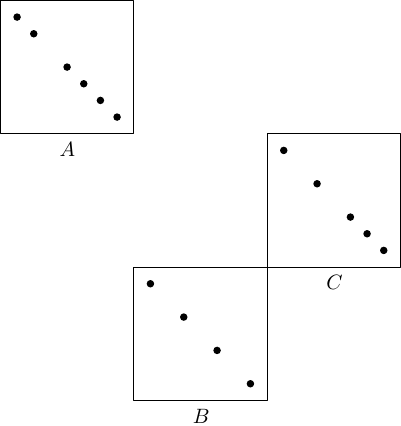}
\end{center}

Now, for a permutation $p\in Av_n(4123,4231)$ with $n\geq 1$, assign the state $(a,b,c)$ to $p$ if, in $\sigma(p)$, the size of $A$ is $a$, the size of $B$ is $b$, and the size of $C$ is $c+1$. We can insert $n+1$ into any of the positions within $\sigma(p)$, and doing so will change the state as follows.

\begin{center}
    \begin{tabular}{ll}
        Beginning State & $(a,b,c)$ \\
         & \\
         & \\
        Insert before $A$ block & $(a+1,b,c)$  \\
        Insert within $A$ block & $(h,b,c), 2\leq h \leq a$  \\
        
        Insert between $A$ and $B$ block & $(1,b,c)$  \\

        Insert within $B$ block & $(1,h,c), 1\leq h \leq b-1$ \\
        Insert between $B$ and $C$ block & $(0,b,c+1)$ \\
        Insert within $C$ block & $(0,0,h), 1\leq h \leq c$ \\
        Insert after $C$ block & $(0,c+1,0)$ \\
    \end{tabular}
\end{center}
In order to encode all of the ways the state may change for a permutation, define $I_p(x,y,z)$ as
\[
I_p(x,y,z) = \sum_{(a,b,c) \text{ is a state obtained by inserting into $p$}} x^ay^bz^c.
\]
Then by the above state changes we get
\begin{align*}
    I_p(x,y,z) &= x^{a+1}y^bz^c + \sum_{h=2}^{a} x^h y^b z^c + xy^bz^c + \sum_{h=1}^{b-1} xy^hz^c + y^bz^{c+1} +\sum_{h=1}^c z^h  + y^{c+1} \\
    &= \sum_{h=1}^{a+1} x^h y^b z^c - xy^bz^c + \sum_{h=1}^{b} xy^hz^c + y^bz^{c+1} +\sum_{h=1}^c z^h  + y^{c+1} \\
    &= \frac{x-x^{a+2}}{1-x}y^bz^c - xy^bz^c + \frac{y-y^{b+1}}{1-y}xz^c +  y^bz^{c+1} + \frac{z-z^{c+1}}{1-z}  + y^{c+1}
\end{align*}
Now, let $B_n(x,y,z)$ be the polynomial defined by
\[
B_n(x,y,z) = \sum_{p\in Av_n(4123,4231) \text{ has state $(a,b,c)$}} x^ay^bz^c.
\]
Then 
\begin{align*}
    B_{n+1}(x,y,z) &= \sum_{p\in Av_n(4123,4231)} I_p(x,y,z) \\
    = &\frac{x}{1-x}B_n(1,y,z) - \frac{x^2}{1-x}B_n(x,y,z) - xB_n(1,y,z) \\
    &+ \frac{xy}{1-y}B_n(1,1,z) - \frac{xy}{1-y}B_n(1,y,z) + zB_n(1,y,z) \\
    &+ \frac{z}{1-z}B_n(1,1,1) -\frac{z}{1-z}B_n(1,1,z) + yB_n(1,1,y).
\end{align*}
Collecting terms gives
\begin{align*}
    B_{n+1}(x,y,z) = &-\frac{x^2}{1-x} B_n(x,y,z) + \left(\frac{x(x-y)}{(1-x)(1-y)} + z \right) B_n(1,y,z) \\
    &+ \left( \frac{xy}{1-y} - \frac{z}{1-z} \right) B_n(1,1,z) + yB_n(1,1,y) + \frac{z}{1-z}B_n(1,1,1).
\end{align*}
Now define $G(u;x,y,z)$ by \[
G(u;x,y,z) = \sum_{n\geq 1} B_n(x,y,z)u^{n-1}.
\] 
Summing and using the previous recurrence, and using $B_1(x,y,z) = 1$, we get
\begin{align*}
    G(u;x,y,z) = 1 + u \Bigg{(} &-\frac{x^2}{1-x} G(u;x,y,z) + \left(\frac{x(x-y)}{(1-x)(1-y)} + z \right) G(u;1,y,z) \\
    &+ \left( \frac{xy}{1-y} - \frac{z}{1-z} \right) G(u;1,1,z) + yG(u;1,1,y) + \frac{z}{1-z}G(u;1,1,1) \Bigg{)}
\end{align*}
and collecting terms gives
\begin{align*}
    \left(1 + \frac{ux^2}{1-x} \right)G(u;x,y,z) =  1  &+ \left(\frac{x(x-y)u}{(1-x)(1-y)} + zu \right) G(u;1,y,z) \\
    &+ \left( \frac{xyu}{1-y} - \frac{zu}{1-z} \right) G(u;1,1,z) \\& + yuG(u;1,1,y)  + \frac{zu}{1-z}G(u;1,1,1) 
\end{align*}

\section{Simplifying the Functional Equation}
First, we multiply through by $1-x$ to obtain
\begin{align*}
    \left(1-x + ux^2 \right)G(u;x,y,z) = & 1-x  + \left(\frac{x(x-y)u}{(1-y)} + (1-x)zu \right) G(u;1,y,z) \\
    &+ \left( \frac{x(1-x)yu}{1-y} - \frac{(1-x)zu}{1-z} \right) G(u;1,1,z) \\ &+ (1-x)yuG(u;1,1,y)  + \frac{(1-x)zu}{1-z}G(u;1,1,1).
\end{align*}
Now, we apply the kernel method to cancel the term on the left. Set $x$ equal to
\[
C(u) = \frac{1-\sqrt{1-4u}}{2u},
\]
and replace $G$ with $H$ where
\[
H(u;y,z) = G(u;1,y,z).
\]
Since $1-C(u)+uC(u)^2 = 0$, we get after some simplification
\begin{align*}
    0 =  1 &+ \left(\frac{-C(u)yu}{1-y} + zu - 1\right) H(u;y,z) \\
    &+ \left( \frac{C(u)yu}{1-y} - \frac{zu}{1-z} \right) H(u;1,z) + yuH(u;1,y)  \\ &+ \frac{zu}{1-z}H(u;1,1).
\end{align*}
Now taking the $H(u;y,z)$ term one side and multiplying by $1-y$ gives
\begin{align*}
    \left((1-y)(1-zu)+C(u)yu\right) H(u;y,z) =  1 -y  &+ 
     \left( C(u)yu - \frac{(1-y)zu}{1-z} \right) H(u;1,z) \\ &+ (1-y)yuH(u;1,y)   + \frac{(1-y)zu}{1-z}H(u;1,1).
\end{align*}
Now we apply the kernel method again to cancel the term on the left. Set $y$ equal to
\[
\phi(u,z) = \frac{1-uz}{1-uC(u)-uz}
\]
and replace $H$ with $F$ where
\[
F(u;z) = H(u;1,z).
\]
Since $(1-\phi(u,z))(1-zu)+C(u)\phi(u,z)u = 0$, we get after some simplification
\begin{align*}
    0 =   1  + 
     \left( \frac{-z^2u+z-1}{1-z} \right) F(u;z) + \phi(u,z)uF(u;\phi(u,z))   + \frac{zu}{1-z}F(u;1).
\end{align*}
Rewrite and multiply by $1-z$ to get

\[
(1-z+z^2u) F(u;z) = 1-z+ (1-z)u\phi(u,z)F(u;\phi(u,z)) + zuF(u;1).
\]

\section{Solving the Bivariate Functional Equation}
At this stage, for simplicity we will suppress dependence on $u$, so that the prior functional equation is written
\[
(1-z+z^2u) F(z) = 1-z+ (1-z)u\phi(z)F(\phi(z)) + zuF(1)
\]
Our motivation for the substitutions to come is as follows. We would like to make a change of variables so that instead of writing $F(z)$ in terms of $F(\phi(z))$, we can write $F(z)$ in terms of $F(qz)$ for some $q$, so that we can treat out functional equation as a \textit{$q$-difference equation} and apply a standard trick. Since $\phi$ is a Möbius transformation and has two fixed points, the change of coordinates that will do this is precisely the change of coordinates that sends one of these fixed points to $0$ and the other to $\infty$.

With this in mind, let $\alpha,\beta$ be the two roots of $uz^2-(1-uC+u)z+1 = 0$ with  
\[
\alpha =  \frac{1 - u(C - 1) -\sqrt{(1-u(C-1))^2-4u}}{2u}
\]
and
\[
\beta =  \frac{1 - u(C - 1) +\sqrt{(1-u(C-1))^2-4u}}{2u}.
\]
Now set
\[
q = \frac{\alpha-1}{\beta-1}, \ \ \ \ \ r = \frac{\alpha}{\beta}.
\]
Define $t$ by
\[
t = \frac{\alpha-z}{q(\alpha-zr)}
\]
and note that $t$ is $0$ when $z=\alpha$ and $t$ is $\infty$ when $z=\beta$, as we wanted. Now set $z$ equal to $Z(t)$ where
\[
Z(t) = \alpha\frac{1-qt}{1-qrt}.
\]
Now, it can be verified that
\[
\phi(Z(t)) = Z(qt).
\]
Now substitute in $Z(t)$ for $z$ and we get
\[
(1-Z(t)+Z(t)^2u)F(Z(t)) = 1-Z(t)+ u(1-Z(t))Z(qt)F(Z(qt)) + uZ(t)F(1)
\]
We would like to simplify this. To do so, note the following.
\begin{lemma}
    We have
    \begin{align*}
        r &= u\alpha^2 \\
        q(\alpha-r)&=r(\alpha-1) \\
        C(1-qr) &= \alpha(1-q)
    \end{align*}
\end{lemma}

\begin{proof}
    To show that $r=u\alpha^2$, it suffices to show that $u\alpha\beta = 1$. Indeed
    \[
    u\alpha\beta = u\frac{(1-u(C-1))^2 - (1-u(C-1))^2 + 4u}{4u^2} = 1.
    \]

    In order to show $q(\alpha-r) = r(\alpha -1 )$, first expand in terms of $\alpha$ and $\beta$ and see that it suffices to show
    \[
    \frac{\alpha-1}{\beta-1}(\alpha-\frac{\alpha}{\beta}) = \frac{\alpha}{\beta}(\alpha-1).
    \]
    Now cancel $\alpha$ and $\alpha-1$ from both sides to see that it suffices to show
    \[
    \frac{1}{\beta-1}(1-\frac{1}{\beta}) = \frac{1}{\beta}.
    \]
    Multiplying both sides by $\beta - 1$ tells us that it suffices to show
    \[
    1-\frac{1}{\beta} = \frac{1}{\beta}(\beta-1)
    \]
    which is evidently true.

    To show that $C(1-qr) = \alpha(1-q)$, we will show that $\frac{\alpha(1-q)}{1-qr} = C$. Expand in $\alpha$ and $\beta$ and then simplify to get
    \[
    \frac{\alpha(1-q)}{1-qr} = \frac{\alpha(1-\frac{\alpha-1}{\beta-1})}{1-\frac{\alpha(\alpha-1)}{\beta(\beta-1)}} = \frac{\alpha(\beta-\alpha)}{\beta -1  - \frac{\alpha(\alpha-1)}{\beta}} = \frac{\alpha\beta(\beta-\alpha)}{\beta(\beta-1)-\alpha(\alpha-1)} = \frac{\alpha\beta}{\alpha+\beta-1}.
    \]
    Now using $\alpha + \beta = \frac{1-u(C-1)}{u}$ and $u\alpha\beta = 1$ we get
    \[
    \frac{\alpha\beta}{\alpha+\beta-1} = \frac{\alpha\beta}{\frac{1-u(C-1)}{u} - 1} = \frac{u\alpha\beta}{1-u(C-1) - u} = \frac{1}{1-uC}.
    \]
    Finally, using $C-1 - uC^2 =0$ we get
    \[
    \frac{1}{1-uC} = C.
    \]

\end{proof}

\begin{lemma}
    We have
    \begin{align*}
        1 - Z(t) &= (1-\alpha)\frac{1-rt}{1-qrt} \\
        1 -\frac{Z(t)}{C} &= \left(1-\frac{\alpha}{C}\right) \frac{1-t}{1-qrt} \\
        1-uCZ(t) &= (1-uC\alpha)\frac{1-q^2rt}{1-qrt}
    \end{align*}
\end{lemma}

\begin{proof}
    By the second part of the previous lemma we have
    \[
    (1-\alpha)\frac{1-rt}{1-qrt} = \frac{1-\alpha + q(\alpha-r)t}{1-qrt} = 1 - \alpha\frac{1-qt}{1-qrt} = 1-Z(t)
    \]
    proving the first claim.

    To prove the second claim, start using the first claim to get
    \[
    C-Z(t) = C-1 + (1-\alpha)\frac{1-rt}{1-qrt} = \frac{C-\alpha + t(r(\alpha-1)+r(q-Cq))}{1-qrt}.
    \]
    Using the second part of the previous lemma we get
    \[
    \frac{C-\alpha + t(r(\alpha-1)+r(q-Cq))}{1-qrt} = \frac{C-\alpha + t(q(\alpha-r)+r(q-Cq))}{1-qrt} = \frac{C-\alpha + t(q\alpha-Crq)}{1-qrt}.
    \]
    Using the third part of the previous lemma (rearranging to get $q\alpha-Crq = \alpha-C$ we get
    \[
    \frac{C-\alpha + t(q\alpha-Crq)}{1-qrt} = \frac{(1-t)(C-\alpha)}{1-qrt}.
    \]
    Dividing $C-Z(t)$ and $\frac{(1-t)(C-\alpha)}{1-qrt}$ each by $C$ gives the second claim.

    To prove the third claim, start using the first claim to get
    \[
    1-uCZ(t) = 1-uC+\frac{uC(1-\alpha)(1-rt)}{1-qrt} = \frac{1-uC\alpha + t(-(1-uC)qr - uCr(1-\alpha))}{1-qrt}.
    \]
    Using the second part of the previous lemma, the above is equal to
    \[
\frac{1-uC\alpha + t(-(1-uC)qr + uCq(\alpha-r))}{1-qrt} = \frac{1-uC\alpha + t(-qr+uCq\alpha)}{1-qrt}.
    \]
    Now combine the first and third part of the previous lemma to get $uC\alpha(1-qr) = r(1-q)$ and apply it (to substitute in for $uC\alpha$ to get
    \[
    \frac{1-uC\alpha + t(-qr+uCq\alpha)}{1-qrt} = \frac{1-uC\alpha + t(-qr+q(r(1-q) + qruC\alpha))}{1-qrt} = \frac{(1-uC\alpha)(1-q^2rt)}{1-qrt}.
    \]
    
\end{proof}

Multiplying the latter two identities give us
\[
1-Z(t)+Z(t)^2u = (1-\alpha+\alpha^2u)\frac{(1-t)(1-q^2rt)}{(1-qrt)^2}.
\]
Also, from the definition of $\alpha$ we have
\[
1-\alpha+\alpha^2u = -u\alpha(C-1)
\]
so 
\[
1-Z(t)+Z(t)^2u = -u\alpha(C-1)\frac{(1-t)(1-q^2rt)}{(1-qrt)^2}.
\]
Using these identities in our earlier equation gives
\begin{align*}
-u\alpha(C-1)\frac{(1-t)(1-q^2rt)}{(1-qrt)^2} F(Z(t)) &= (1-\alpha)\frac{1-rt}{1-qrt} \\
&+ u\alpha(1-\alpha)\frac{(1-rt)(1-q^2t)}{(1-qrt)(1-q^2rt)}F(Z(qt)) \\
&+ u\alpha\frac{1-qt}{1-qrt}F(1) 
\end{align*}
Now isolating $F(Z(t))$ and canceling a $(1-qrt)$ factor gives
\begin{align*}
F(Z(t)) &= \frac{(1-\alpha)}{u\alpha(1-C)}\frac{(1-rt)(1-qrt)}{(1-t)(1-q^2rt} \\
&+ \frac{1-\alpha}{1-C}\frac{(1-rt)(1-qrt)(1-q^2t)}{(1-t)(1-q^2rt)^2}F(Z(qt)) \\
&+ \frac{1}{1-C}\frac{(1-qt)(1-qrt)}{(1-t)(1-q^2rt)}F(1).
\end{align*}
Let us define $\lambda$ by
\[
\lambda = \frac{1-\alpha}{1-C}
\]
and notice that 
\[
\lambda = \frac{1-\alpha}{1-C} = \frac{1-qr}{1-r}
\]
by Lemma $3.1$.
Using $\lambda$, the above equation becomes
\begin{align*}
F(Z(t)) &= \frac{(1-\alpha)}{u\alpha(1-C)}\frac{(1-rt)(1-qrt)}{(1-t)(1-q^2rt)} \\
&+ \lambda\frac{(1-rt)(1-qrt)(1-q^2t)}{(1-t)(1-q^2rt)^2}F(Z(qt)) \\
&+ \frac{1}{1-C}\frac{(1-qt)(1-qrt)}{(1-t)(1-q^2rt)}F(1).
\end{align*}
Now we would like to do a substitution that will make the coefficient of $F(Z(qt))$ into $\lambda$, and will also get rid of the term with no $F$ factor.

For the first of these tasks, we would like a function $w$ so that 
\[
\frac{w(qt)}{w(t)} = \frac{(1-rt)(1-qrt)(1-q^2t)}{(1-t)(1-q^2rt)^2}.
\]
Notice that
\[
w(t) = \frac{(1-t)(1-qt)}{(1-rt)(1-qrt)^2}
\]
does exactly this.
So if we set $I(t) = (C-1)w(t)F(Z(t))$, then we get
\begin{align*}
    I(t) -\lambda I(qt) &= \frac{\alpha-1}{u\alpha}\frac{(1-qt)}{(1-qrt)(1-q^2rt)} - \frac{(1-qt)^2}{(1-rt)(1-qrt)(1-q^2rt)}F(1)\\
    &= \frac{C(1-q)}{1-r}\frac{(1-qt)}{(1-qrt)(1-q^2rt)} - \frac{(1-qt)^2}{(1-rt)(1-qrt)(1-q^2rt)}F(1).
\end{align*}
We would like our substitution to also get rid of the term with no $F$ factor. To do this, instead set
\[
J(t) = (C-1)w(t)F(Z(t)) + \frac{C}{r(1-qrt)}
\]
and notice that this does cancel the constant term, so that
\[
J(t) -\lambda J(qt) = - \frac{(1-qt)^2}{(1-rt)(1-qrt)(1-q^2rt)}F(1).
\]
Now this is in the form that we may use a standard trick. Write $J(t) = \sum_{n\geq 0} j_n t^n$ and $\frac{(1-qt)^2}{(1-rt)(1-qrt)(1-q^2rt)} = B(t) = \sum_{n\geq 0} b_nt^n$. Reading this equation off coefficientwise then gives
\[
j_n - \lambda q^nj_n = -b_n F(1).
\]
so that solving for $j_n$ gives
\[
j_n = -F(1)\frac{b_n}{1-\lambda q^n}. 
\]
Summing over all $t^n$, this gives us
\[
J(t) = -F(1)\sum_{n\geq 0}\frac{b_n}{1-\lambda q^n}t^n.
\]
Now, setting $t=1$ in this equation gives us
\[
J(1) = -F(1)\sum_{n\geq 0}\frac{b_n}{1-\lambda q^n}.
\]
Setting $t=1$ in our definition for $J(t)$ gives us
\[
J(1) = \frac{C}{r(1-qr)}
\]
so that in fact
\[
\frac{C}{r(1-qr)} = -F(1)\sum_{n\geq 0}\frac{b_n}{1-\lambda q^n}
\]
and finally
\[
F(1) = -\frac{C}{r(1-qr)\sum_{n\geq 0}\frac{b_n}{1-\lambda q^n}}.
\]
This finally gives us an expression for $F(1)$. What remains is to find a nice explicit expression for the coefficients $b_n$. 

By doing a partial fraction decomposition, we have
\[
\begin{aligned}
B(t) = \frac{(1-qt)^2}{(1-rt)(1-qrt)(1-q^2rt)}
={}&\frac{(r-q)^2}{r^2(1-q)^2(1+q)}\,\frac{1}{1-rt}\\[3pt]
&-\frac{q(1-r)^2}{r^2(1-q)^2}\,\frac{1}{1-qrt}\\[3pt]
&+\frac{q(1-qr)^2}{r^2(1-q)^2(1+q)}\,\frac{1}{1-q^2rt}.
\end{aligned}
\]
Using $C = \frac{q(1-r)^2}{(r-q)^2}$ and $\lambda = \frac{1-qr}{1-r}$ (these identities can be proven similarly to Lemma $3.1$ by reducing down to $\alpha$ and $\beta$), and setting
\[
\eta = \frac{(r-q)^2}{r^2(1-q)^2(1+q)}
\]
we get
\[
\begin{aligned}
B(t) = \eta \left(\frac{1}{1-rt} - \lambda \frac{1}{1-qrt} + C \lambda^2 \frac{1}{1-q^2rt} \right).
\end{aligned}
\]
Hence
\[
b_n = \eta r^n ((1-\lambda q^n) + C\lambda^2q^{2n}).
\]
Substituting this into our expression for $F(1)$ gives
\[
F(1) = -\frac{C}{r(1-qr)\eta\left(\frac{1}{1-r} + C\lambda^2 \sum_{n\geq 0} \frac{(rq^2)^n}{1-\lambda q^n}\right) }.
\]
In fact, we can remove $\eta$ entirely from this expression by proving the following identity.
\begin{lemma}
We have
    \[
    r(1-qr)\eta = uC(1-r).
    \]
\end{lemma}
\begin{proof}
    Similarly to Lemma $4.1$, we can show that $u = \frac{(r-q)^2}{r(1-q)^2}$ by reducing down to $\alpha$ and $\beta$. By the definition of $\eta$ and this fact we have
    \[
    r(1-qr)\eta = \frac{(1-qr)(r-q)^2}{r(1-q)^2(1+q)} = u\frac{1-qr}{1+q}.
    \]
    Using $C(1+q) = \frac{1-qr}{1-r}$ gives
    \[
    u\frac{1-qr}{1+q} = uC(1-r).
    \]
\end{proof}

Using this, we get a simpler expression
\[
F(1) = -\frac{1}{u(1-r)\left(\frac{1}{1-r} + C\lambda^2 \sum_{n\geq 0} \frac{(rq^2)^n}{1-\lambda q^n}\right) }.
\]
Returning to the original context, we have now proved the following theorem.
\begin{theorem}
    Let $C(u) = \frac{1-\sqrt{1-4u}}{2u}$, $\alpha(u) = \frac{1 - u(C(u) - 1) -\sqrt{(1-u(C(u)-1))^2-4u}}{2u} $, $\beta(u) = \frac{1 - u(C(u) - 1) +\sqrt{(1-u(C(u)-1))^2-4u}}{2u} $, $q(u) = \frac{\alpha(u)-1}{\beta(u)-1}$, $r(u) = \frac{\alpha(u)}{\beta(u)}$, and $\lambda = \frac{1-\alpha(u)}{1-C(u)}$.
    The generating function for $|Av_n(4123,4231)|$ is
    \begin{align*}
        \sum_{n\geq 0} &|Av_n(4123,4231)| u^n = 1 + u F(1)(u) \\ &=  1 -\frac{u}{u(1-r(u))\left(\frac{1}{1-r(u)} + C(u)\lambda(u)^2 \sum_{n\geq 0} \frac{(r(u)q(u)^2)^n}{1-\lambda(u) q(u)^n}\right) }
    \end{align*}
\end{theorem}

\section{Singularities}
Notice that the above formula not only gives us a formula for the generating function $\sum_{n\geq 0} |Av_n(4123,4231)| u^n$ on its radius of convergence, but also a \textit{meromorphic continuation} of this generating function past its radius of convergence. Indeed, notice that $q$ increases from $0$ to $1$, and let $u_* > 0$ be such that $q(u_*) = 1$. Then for $0<b<u_*$, all of $C,q,r,\lambda$ are analytic on a small complex neighborhood of $[0,b]$ and $|q|$ and $|rq^2|$ are uniformly bounded below 1. Hence $1-\lambda q^n$ converges uniformly to $1$ and the tail of the series $\sum_{n\geq 0} \frac{(rq^2)^n}{1-\lambda q^n}$ converges uniformly. We can take finitely many terms at the beginning of this series to be meromorphic (since some $1-\lambda q^n$ may be equal to $0$), and together with the remaining parts of the above equation we get a meromorphic continuation of the generating function $\sum_{n\geq 0} |Av_n(4123,4231)| u^n$ on an open neighborhood of $[0,b]$. Since meromorphic continuations extend over unions of nested sets, this means that we get a meromorphic continuation of the generating function $\sum_{n\geq 0} |Av_n(4123,4231)| u^n$ on $[0,u_*)$.

Our goal for this section will be to show that generating function for permutations avoiding $4123$ and $4231$ is not D-finite. In order to do this, it suffices to show that a meromorphic continuation of this generating function has infinitely many singularities. 

First, we prove the following.
\begin{lemma}
    There is a sequence $u_1 < u_2 < u_3 < ...$ so that for all $n$ we have
    \[
    \lambda(u_n)q(u_n)^n = 1.
    \]
    and $u_n < u_*$.
\end{lemma}
\begin{proof}
     Using $\lambda = C(1+q)$ and $\frac{q}{(1+q)^2} = C(C-1)^2$, we can write $C$ and hence also $\lambda$ entirely in terms of $q$. Using this, choose $q_n\in (0,1)$ with $\lambda(q_n) q_n^n = 1$. This is because $\lambda(0)0^n = 0$ and $\lambda(1)1^n = 2C(1) > 1$ (viewing $C$ as a function of $q$), so we can use the intermediate value theorem to find a $q_n \in (0,1)$ with $\lambda q_n^n = 1$. This gives us
     \[
     C = \frac{1}{q_n^n(1+q_n)}
     \]
       Now since $u = \frac{C-1}{C^2}$ we set
    \[
    u_n=q_n^n(1+q_n) \left(1-q_n^n(1+q_n)\right)
    \]
    and this $u_n$ will give us $\lambda(u_n)q(u_n)^n = 1$. Since $u_*$ is the first place where $q$ evaluates to $1$, then in fact $u_n < u_*$.

    Now we wish to show that $u_n < u_{n+1}$. First, it can be checked that $q(u)$ and $\lambda(u)$ are positive strictly increasing functions of $u$. So the functions $h_n = \lambda(u)q(u)^n$ are positive and strictly increasing. Now notice that
    \[
    h_{n+1}(u_n) = q(u_n)h_n(u_n) = q(u_n) < 1.
    \]
    Since $h_{n+1}(u_{n+1}) = 1$, then we must have $u_n < u_{n+1}$.
\end{proof}

Define $D(u)= \frac{1}{1-r(u)} + C(u)\lambda(u)^2 \sum_{n\geq 0} \frac{(r(u)q(u)^2)^n}{1-\lambda(u) q(u)^n}$.
Notice now that each $u_n$  gives a pole of $D(u)$. In fact, $\lim_{u\rightarrow u_n^-} D(u) = \infty$ and $\lim_{u\rightarrow u_n^+} D(u) = -\infty$ for each $n$. Thus since $D(u)$ is itself continuous, we can find $v_n \in (u_n, u_{n+1})$ so that $D(v_n) = 0$.

But then each $v_n$ is a singularity of $F(1)(u)$. This gives a sequence $\{ v_n \}_{n=1} ^\infty$ of singularities of $F(1)(u)$, with $v_n < u_*$. Thus all of these $v_n$ are singularities of this same meromorphic continuation, and since there are infinitely many of these, then this meromorphic continuation is not D-finite. Hence, we obtain the following.

\begin{theorem}
    The generating function
    \[
    \sum_{n\geq 0} |Av_n(4123,4231)| u^n
    \]
    is not D-finite.
\end{theorem}

Perhaps what is interesting about this proof is that, while we have proven the existence of infinitely many singularities, we have not actually said where any of them precisely are.

\section{Future Directions}

Together with the result of Zinn-Justin \cite{Zinn-Justin}, we now have results that give some kind of explicit form for the generating function and show that it is not D-finite, for $2$ of the $3$ cases conjectured to not be differentiably algebraic in Albert et al. \cite{Albert}. This of course leaves the remaining case.

\begin{question}
    What more can we say about $Av_n(4321,4231)$?
\end{question}

We did try the same approach that has worked for the other $2$ cases to this remaining one, but were not successful. This perhaps should not be a surprise, as the other $2$ cases are related by a common refinement for which the approach also works, and this case is not extremely similar to those cases when we make a functional equation by maximum insertion. But maybe there is something different that can be done for the remaining case.

\end{document}